\documentclass[11pt,a4paper]{article}
\usepackage{amsmath}
\usepackage{amssymb}
\usepackage{amsthm}
\usepackage{amsfonts}
\usepackage{enumerate}
\usepackage{verbatim}
\usepackage{hyperref}
\usepackage{breakurl,url}
\usepackage{bm}
\usepackage{color}
\usepackage{mathtools} 
\usepackage{pstricks}
\usepackage{pst-node}
\usepackage{pst-plot}
\usepackage{algorithm}
\usepackage{algorithmic}
\usepackage{pst-poly}
\usepackage{caption,subcaption} 
\usepackage[margin=1.3in]{geometry}
\usepackage{mathtools}
\usepackage{caption,subcaption} 
\usepackage{multirow}           
\usepackage[margin=1.3in]{geometry}
\newtheorem{theorem}{Theorem}

\theoremstyle{definition}

\newtheorem{example}{Example}
\newtheorem{remark}{Remark}

\begin{document}



\title{Further Results on the Unique Solvability of New Generalized Absolute Value Equations}

\author{Shubham Kumar$^{a,1}$ and Joydip Dhar$^{a,2}$\\
\emph{\small $^{a}$Department of Engineering Sciences,}
\emph{\small Atal Bihari Vajpayee - Indian Institute of Information Technology}\\
\emph{\small and Management Gwalior, Madhya Pradesh, 474015, India}\\
\emph{\small $^1$Email: shub.srma@gmail.com, $^2$Email: jdhar@iiitm.ac.in, }}
\date{}
\maketitle


\begin{abstract} 

In this paper, we further study the unique solvability conditions for the new generalized absolute value equations (NGAVE).
We establish new solvability conditions for the NGAVE and compare our findings with the existing results in the literature.



\end{abstract}





\section{Introduction}
 The NGAVE is defined as
	  \begin{equation} \label{Equ1}
	Ax -\vert Bx \vert =d,
\end{equation}
where $A,B \in \mathbb{R}^{n\times n},$ $d \in \mathbb{R}^{n}$ are given and $x \in \mathbb{R}^{n}$ is to be determine.

\noindent A well-known special case of the NGAVE (\ref{Equ1}) is the absolute value equation (AVE), which takes the form
\begin{equation} \label{Equ2}
	Ax -\vert x \vert =d,
\end{equation}
where $\vert \cdot \vert$ denotes the absolute value.


The NGAVE (\ref{Equ1}) was initially introduced by Wu \cite{ShiLiangWu2021NGAVE} in 2021, who established necessary and sufficient conditions for its unique solvability. Later, Khaldi et al. \cite{KhaldiNGAVE2024} derived new sufficient conditions for the unique solvability of the NGAVE and proposed Picard’s method as well as the generalized Newton method for its numerical solution. Yang et al. \cite{ShiLiangWuNGAVE_SOR2023} presented the SOR-like method for the numerical solution of the NGAVE (\ref{Equ1}). 
In the literature, numerous conditions for the unique solvability of the AVE have been established; see, for example, \cite{kumar2026unique,Mangasarian2006,rohn2004theorem,wang2026some,wu2018unique}.
For a comprehensive discussion on various types of absolute value equations, interested readers may refer to the recent survey articles \cite{Hladik2025Survey,ShubhamOpt.Lett}.


Due to the NGAVE equivalence relation with the vertical linear complementarity problem and its application in engineering fields such as game theory and linear programming, the NGAVE has become an active area of research.
To the best of our knowledge, there are comparatively few results on the unique solvability of the NGAVE in contrast to the AVE. This motivates us to write this paper.

 The main contributions of this work are as follows. We develop new sufficient conditions for the unique solvability of the NGAVE based on the P-matrix property and norm-based criteria. Moreover, we establish a necessary and sufficient condition for the unique solvability of the NGAVE. An illustrative example is provided to highlight the effectiveness of this condition in determining whether a given NGAVE possesses a unique solution or not possesses a unique solution.


The existing literature on the unique solvability of the NGAVE is summarized in Table~\ref{Table_1}.
\begin{table}[htbp]
\centering
\caption{Summary of Unique Solvability Conditions for the NGAVE in the Literature}
\label{Table_1}
\small
\begin{tabular}{p{3.5cm}c p{4cm} p{5cm}}
\hline
Author(s) & Year & Work & Results \\
\hline
Wu \cite{ShiLiangWu2021NGAVE}
& 2021
& Necessary and sufficient conditions
& Based on singular values, spectral radius, row-$\mathcal{W}$ property and $P$-matrix \\

Yang and Wu \cite{ShiLiangWuNGAVE_SOR2023}
& 2023
& Numerical method
& SOR-like method \\

Khaldi and Achache \cite{KhaldiNGAVE2024}
& 2024
& Sufficient conditions only and numerical methods
& Generalized Newton method and Picard's method \\

\textbf{Proposed Work}
& 2026
& Necessary and sufficient conditions
& Based on matrix norms, $P$-matrix and interval matrices \\
\hline
\end{tabular}
\end{table}


In this paper, we denote by $\sigma_{\max}(A)$ and $\sigma_{\min}(A)$ the maximum and minimum singular values of the matrix $A$, respectively. $I$ denotes the identity matrix of appropriate size. For a matrix $A$, the spectral radius is denoted by $\rho(A)$, and $||A||_2$ represents the spectral norm. A matrix $A$ is said to be a P-matrix if all its principal minors are positive.
An interval matrix is given by $[A,C]= \{B \in \mathbb{R}^{n \times n} : A \leq B \leq C \}.$ 
The interval matrix is called regular if all matrices contained in the interval are nonsingular; otherwise, it is termed singular.


\section{New unique solvability conditions for the NGAVE} \label{section1}

In this section, we discuss the new condition for the unique solvability of the NGAVE.

\noindent Firstly, we recall the following results for the AVE (\ref{Equ2}).

\begin{theorem} \cite{kumar2026unique,wang2026some} \label{Thm 01}
The following conditions guarantee that the AVE (\ref{Equ2}) admits a unique solution for every $d \in \mathbb{R}^{n}:$
\begin{enumerate}
\item $A-I$ is a P-matrix.
\item $\|(A + I)^{-1}\|_2 < \frac{1}{2}.$
\item $\|(A - I)^{-1}\|_2 < \frac{1}{2}.$
\end{enumerate}
\end{theorem}

\begin{theorem} \cite{wu2018unique} \label{Thm 02}
The AVE (\ref{Equ2}) has a unique solution for any $d \in \mathbb{R}^{n}$ if and only if the interval matrix $[A-I, A+I]$ is regular.
\end{theorem}

\noindent Now, we present the following sufficient conditions for the NGAVE.

\begin{theorem} \label{Thm Main 02}
The NGAVE (\ref{Equ1}) has a unique solution for each $d \in \mathbb{R}^{n}$ if any one of the following conditions is satisfied:
\begin{enumerate}
\item $AB^{-1}-I$ is a P-matrix.
\item $\|(AB^{-1} + I)^{-1}\|_2 < \frac{1}{2}.$
\item $\|(AB^{-1} - I)^{-1}\|_2 < \frac{1}{2}.$
\end{enumerate}
\end{theorem}
\begin{proof}
 The NGAVE (\ref{Equ1}) can be written in the following form, when matrix $B$ is nonsingular
\begin{equation} \label{Equ5}
AB^{-1}y-|y|=d, ~~~ with ~~~ y=Bx,
\end{equation}
which is an equivalent form of AVE (\ref{Equ2}). So by Theorem \ref{Thm 01}, if $AB^{-1}-I$ is a P-matrix or $||(AB^{-1} \pm I)^{-1}||_{2} < 0.5$, then the system (\ref{Equ5}) admits a unique solution for all $d \in \mathbb{R}^{n}.$ This completes the proof.
\end{proof}

\noindent In support of our results, let us consider the following example.
\begin{example} \label{Ex 01}
The NGAVE
	\begin{equation} \label{Equ6}
		\begin{bmatrix}
			3 & 0 & 0\\
			0 & 4 & 0\\
			0 & 0& 5
		\end{bmatrix}
		\begin{bmatrix}
			x_1 \\
			x_2  \\
			x_3
		\end{bmatrix}
		-
	\left|	\begin{bmatrix}
			0.5 & 0 & 0\\
			0 & 0.1 & 0\\
			0 & 0 & 1
		\end{bmatrix}
		\begin{bmatrix}
			x_1 \\
			x_2 \\
			x_3
		\end{bmatrix} \right|
		=
		\begin{bmatrix}
			2.5 \\
			-4.1 \\
			0
		\end{bmatrix},
	\end{equation}
\end{example}
has a unique solution $x_{1}=1$, $x_{2}=-1$ and $x_{3}=0.$ Moreover, conditions of Theorem \ref{Thm Main 02} are satisfying as follows: $\|AB^{-1} - I)^{-1}\|_2 = 0.25 < 0.5$, $\|AB^{-1} + I)^{-1}\|_2 = 0.1667 < 0.5$ and 
the matrix
\begin{equation*}
 	AB^{-1} - I =
 	\begin{bmatrix}
 		5 & 0 & 0\\
 		0 & 39 & 0\\
 		0 & 0 & 4
 	\end{bmatrix}
 \end{equation*}
 is a P-matrix, since all its principal minors are positive. Therefore, the NGAVE (\ref{Equ6}) has a unique solution for all $d \in \mathbb{R}^{3}.$


\noindent Regarding the unique solvability of NGAVE, the following conditions are discussed in the literature.
 
\begin{theorem} \label{Thm Main 03}
The NGAVE (\ref{Equ1}) has a unique solution for every $d \in \mathbb{R}^{n}$ if any of the following conditions are satisfied:
\begin{enumerate}
\item \cite{KhaldiNGAVE2024} $\sigma_{max}(B) < \sigma_{min}(A).$
\item \cite{KhaldiNGAVE2024} $||A^{-1}||_{2}\vert \vert B \vert \vert_{2} <1.$
\item \cite{ShiLiangWu2021NGAVE} $\rho(|BA^{-1}|) < 1$.
\item \cite{ShiLiangWu2021NGAVE} $\sigma_{max}(BA^{-1})<1.$
\item \cite{KhaldiNGAVE2024} $A^{T}A-\vert \vert B \vert \vert_{2}^{2}I$ is a positive definite matrix.
\end{enumerate}
\end{theorem}


\noindent Now, we consider the following example and compare our conditions with those of Theorem \ref{Thm Main 03}.

\begin{example} \label{Ex02}
Let us consider the following matrices
	\begin{equation*}
A=	
	\begin{bmatrix}
		1.1 &  5\\
		-0.11  &  1.1
		\end{bmatrix},
~~~ B=
		\begin{bmatrix}
			1 &  0 \\
			0 & 1
		\end{bmatrix}.
	\end{equation*}
	
\noindent The corresponding NGAVE has a unique solution for each $d \in \mathbb{R}^{2},$ since
\begin{equation*}
 AB^{-1}-I =
  	\begin{bmatrix}
  		0.1 &  5\\
  		-0.11  &  0.1
  	\end{bmatrix}
  \end{equation*}
is a P-matrix.

We now verify the conditions of Theorem \ref{Thm Main 03} and observe that none of them is satisfied, as shown below:
\begin{enumerate}
\item $\sigma_{min}(A)=0.3367 \ngtr 1 = \sigma_{max}(B).$
\item $\rho(|BA^{-1}|)= 1.0464 \nless 1.$
\item $||A^{-1}||_{2}\vert \vert B \vert \vert_{2}= 2.9697 \nless 1.$
\item $\sigma_{max}(BA^{-1})= 2.9697 \nless 1.$
\item The matrix 
\begin{equation*}
 A^{T}A-\vert \vert B \vert \vert_{2}^{2}I =
  	\begin{bmatrix}
  		0.2221 &  5.379\\
  		5.379  &  25.21
  	\end{bmatrix}
  \end{equation*}
 is not a positive definite.
\end{enumerate}
\end{example}


\noindent In this example, none of the conditions stated in Theorem \ref{Thm Main 03} are satisfied for the corresponding NGAVE. Hence, our condition is applicable in situations where the conditions of Theorem \ref{Thm Main 03} fail to determine the unique solvability of the NGAVE (\ref{Equ1}).



\noindent Since the conditions established in Theorems \ref{Thm Main 02} and \ref{Thm Main 03} are sufficient but not necessary, there remains room for further improvement. In particular, there are examples for which the conditions of Theorem \ref{Thm Main 02} hold, whereas those of Theorem \ref{Thm Main 03} fail, and vice versa. This demonstrates that neither theorem dominates the other. Consequently, the two results are complementary and, when considered together, provide a wider class of sufficient conditions for the unique solvability of the NGAVE.


\noindent Now, we present the following necessary and sufficient condition for the NGAVE.

\begin{theorem} \label{Thm Main 01}
The NGAVE (\ref{Equ1}) has a unique solution for each $d \in \mathbb{R}^{n}$ if and only if the interval matrix $[AB^{-1}-I, AB^{-1}+I]$ is regular.
\end{theorem}
\begin{proof}
The proof is similar to Theorem \ref{Thm Main 02}. If $B$ is nonsingular then the NGAVE $Ax-|Bx|=d$ can be written in the following form
\begin{equation} \label{Equ3}
AB^{-1}y-|y|=d, ~~~ with ~~~ y=Bx.
\end{equation}
or
\begin{equation} \label{Equ4}
\bar{A}y-|y|=d, ~~~ where ~~~ \bar{A}=AB^{-1},
\end{equation}
which is the equivalent form of \ref{Equ2}. Therefore, by Theorem \ref{Thm 02} if $[ \bar{A}-I, \bar{A}+I]$ is regular if and only if the equation (\ref{Equ4}) has a only one solution for each $d \in \mathbb{R}^{n}$. This completes the proof.
\end{proof}

\begin{remark}
If the sufficient conditions are satisfied, then the NGAVE (\ref{Equ1}) has a unique solution for each $d \in \mathbb{R}^{n}$. Still, if the sufficient conditions are not satisfied, then we can not say anything about the unique solvability of the NGAVE (\ref{Equ1}). We now provide an example to highlight another feature of Theorem \ref{Thm Main 01}.
\end{remark}

\begin{example} \label{Ex03}
Let us consider the following NGAVE
	\begin{equation} \label{Equ7} 
		\begin{bmatrix}
			0.9  & 1\\
			0 &  0.7
		\end{bmatrix}
		\begin{bmatrix}
			x_1 \\
			x_2 
		\end{bmatrix}
		-
	\left|	\begin{bmatrix}
			1 & 0\\
			0 & 1 
		\end{bmatrix}
		\begin{bmatrix}
			x_1 \\
			x_2
		\end{bmatrix} \right|
		=
		\begin{bmatrix}
			d_1 \\
			d_2
		\end{bmatrix}.
	\end{equation}
\end{example}
The sufficient conditions of Theorem \ref{Thm Main 02} and Theorem \ref{Thm Main 03} are not satisfying here, as follows:
\begin{enumerate}
\item $\sigma_{min}(A)=0.4335 \ngtr 1 = \sigma_{max}(B).$
\item $\rho(|BA^{-1}|)= 1.4286 \nless 1.$
\item $||A^{-1}||_{2}\vert \vert B \vert \vert_{2} = 2.3068 \nless 1.$
\item $\sigma_{max}(BA^{-1})=2.3068 \nless 1.$
\item $||(AB^{-1}-I)^{-1}||=34.9473 \nless 0.5.$
\item $||(AB^{-1}+I)^{-1}||=0.7362 \nless 0.5.$
\item The matrix 
\begin{equation*}
 A^{T}A-\vert \vert B \vert \vert_{2}^{2}I =
  	\begin{bmatrix}
  		-0.19 &  0.9\\
  		0.9  &  0.49
  	\end{bmatrix}
  \end{equation*}
 is not a positive definite matrix.
 \item The matrix 
 \begin{equation*}
  AB^{-1}-I =
   	\begin{bmatrix}
   		-0.1 &  1\\
   		0  &  -0.3
   	\end{bmatrix}
   \end{equation*}
is not a P-matrix.
\end{enumerate}
Therefore, the above sufficient conditions do not allow us to conclude whether the NGAVE (\ref{Equ7}) possesses a unique solution or not. 
Now with the help of Theorem \ref{Thm Main 01}, we can say that the NGAVE (\ref{Equ7}) does not have a unique solution for all $d=(d_1, d_2) \in \mathbb{R}^{2},$ because the interval matrix $[AB^{-1}-I, AB^{-1}+I]$ is not regular. Since there exists a singular matrix
\[
  	\begin{bmatrix}
  		0 &  0\\
  		0  &  0
  	\end{bmatrix} \in
\left[
\begin{bmatrix}
-0.1 & 1\\
0 & -0.3
\end{bmatrix},
\begin{bmatrix}
1.9 & 1\\
0 & 1.7
\end{bmatrix}
\right]
= [AB^{-1}-I,\ AB^{-1}+I].
\]
  

\section{Conclusions} \label{section4}
In this study, we discussed the unique solvability of the NGAVE. We also compare our condition with the existing conditions. In future work, developing efficient numerical methods for solving the NGAVE would be an interesting research direction.



\bigskip
\noindent {\bf Conflict of interest.} The authors confirm that there is no conflict of interest.


\bigskip
\noindent {\bf Acknowledgment.} The author, Shubham Kumar, gratefully acknowledges the financial support provided by the ABV–Indian Institute of Information Technology and Management, Gwalior, under the Institute Post-Doctoral Fellowship (IPDF), Application No. IPDF-Jan-2026-ES-02.



\bibliographystyle{abbrv}
\bibliography{NGAVE_ref}

\end{document}